\documentclass[11pt]{amsart}
\usepackage[margin=1.2in]{geometry}
\usepackage{amsmath,amssymb,amsthm,booktabs,hyperref,enumitem}
\newtheorem{theorem}{Theorem}
\newtheorem{proposition}[theorem]{Proposition}
\newtheorem{lemma}[theorem]{Lemma}

\theoremstyle{definition}
\newtheorem{definition}[theorem]{Definition}

\newtheorem{remark}[theorem]{Remark}

\newcommand{\R}{\mathbb{R}}
\newcommand{\Q}{\mathbb{Q}}
\newcommand{\C}{\mathbb{C}}
\newcommand{\Z}{\mathbb{Z}}
\newcommand{\Hy}{\mathbb{H}}
\newcommand{\PSL}{\mathrm{PSL}}
\newcommand{\PGL}{\mathrm{PGL}}
\newcommand{\SL}{\mathrm{SL}}
\newcommand{\SU}{\mathrm{SU}}
\newcommand{\PU}{\mathrm{PU}}
\newcommand{\tr}{\operatorname{tr}}
\newcommand{\Ad}{\operatorname{Ad}}
\newcommand{\Gal}{\operatorname{Gal}}
\newcommand{\cj}[1]{\overline{#1}}      

\title[Cocompact semi-arithmetic examples of arithmetic dimension two]
{Cocompact semi-arithmetic surfaces\\ of arithmetic dimension two \\
and exponential growth of mean multiplicities}
\author{A. Zuevsky}
\address{Institute of Mathematics, Czech Academy of Sciences, Zitna 25, Prague, Czech Republic}
\email{zuevsky@yahoo.com}

\begin{document}

\begin{abstract}
In \cite{BCDTP} it was proven that semi-arithmetic Fuchsian groups of arithmetic dimension 
two which admit a modular embedding have exponential growth of mean multiplicities (EGMM) 
in their length spectrum. The examples listed in their paper are triangle groups and 
McMullen Veech groups. The only cocompact ones are triangle groups. 
We consider, following Stover, two Fuchsian 
groups $\Gamma_8$, $\Gamma_{12}$ obtained from the Deraux-Parker-Paupert lattices 
$S(8,\bar\sigma_4)$ and $S(12,\bar\sigma_4)$. By a computation in exact 
arithmetic in a cyclotomic field, with all real signs certified by interval arithmetic and 
cross-checked by an independent implementation, we show that their invariant trace fields 
are $\Q(\sqrt2,\sqrt7)$ and $\Q(\sqrt3,\sqrt7)$ and that they have arithmetic dimension two. 
Under the assumption that these groups are cocompact lattices (a result of Stover), 
they are semi-arithmetic, commensurable neither with arithmetic, triangle or Veech groups 
nor with each other, and they admit modular embeddings by Stover theorem. 
Hence, based on the cited theorem of Belolipetsky et al., they have EGMM.  
\end{abstract}


\maketitle


\section{Introduction}
\label{secintro}

\subsection{Length spectra, multiplicities and quantum chaos}

Let $\Gamma\subset\PSL_2(\R)$ be a Fuchsian group of finite covolume and let
$S=\Gamma\backslash\Hy$ be the corresponding hyperbolic surface, more precisely,
orbifold.
  Closed geodesics on $S$ correspond to conjugacy classes of hyperbolic
elements $\gamma\in\Gamma$, and the closed geodesic of $\gamma$ has length
$\ell(\gamma)=2\operatorname{arcosh}(|\tr\gamma|/2)$. 
 The \emph{length spectrum} of $S$
is the set of these lengths together with their \emph{multiplicities} $g(\ell)$, the
numbers of closed geodesics of length $\ell$. 
 By the prime geodesic theorem of Huber
and Selberg, the number $N(\ell)$ of closed geodesics of length at most $\ell$ satisfies
$N(\ell)\sim e^{\ell}/\ell$ as $\ell\to\infty$.
  Let $N'(\ell)$ denote the number of
 distinct lengths at most $\ell$. 
  How much smaller than $N(\ell)$ is $N'(\ell)$?
The \emph{mean multiplicity} $\langle g(\ell)\rangle$ is a function that describes the
average number of closed geodesics sharing a length near $\ell$. 
  It is defined by
$N(\ell)\sim\int_0^{\ell}\langle g(x)\rangle\,dN'(x)$ \cite{BCDTP, Bol93}. For a generic
surface one expects the lengths to be almost simple,  
  i.e., the mean multiplicity to be 
bounded \cite{BGGS97}. 
  Following \cite{BCDTP} (see also \cite{2026Z, Z}), we say that $S$ (or $\Gamma$) 
 has \emph{exponential growth of the mean multiplicities} (EGMM) if 
$\langle g(\ell)\rangle\ge e^{C\ell}$ for some $C>0$ and all large $\ell$. 
On average exponentially many closed geodesics share the same length. 

This property is of interest in mathematical physics. The geodesic flow of $S$ is the
standard model of a classically chaotic system, and the Laplace-Beltrami operator of
$S$ is its quantization. Its eigenvalues are the quantum energy levels, and by the
Selberg trace formula they are determined by the classical periodic orbits, i.e., by
the length spectrum. 
 According to the conjecture of Bohigas, Giannoni and Schmit
\cite{BGS84}, the local statistics of the energy levels of a chaotic system should
follow random matrix theory. 
 For arithmetic surfaces, however, the statistics are those
of a Poisson process, as for integrable systems \cite{Sar95, BGGS97}. 
 Luo and Sarnak
\cite{LS94} proved a lower bound for the number variance that is consistent with
Poisson statistics, and the qualitative explanation is the presence of very large
multiplicities in the length spectrum \cite{Sar95}.
  That arithmetic surfaces have EGMM
was observed numerically by Aurich and Steiner \cite{AS88}. 
  They are noticed to be typical of
arithmetic groups by Bogomolny, Georgeot, Giannoni and Schmit \cite{BGGS92, BGGS97},
and follows rigorously from the bounded clustering property of Luo and Sarnak
\cite{LS94}, as shown in detail by Bolte \cite{Bol93}. 
  Thus,  EGMM is a basic dynamical 
feature that distinguishes arithmetic surfaces from generic ones, and one can ask
whether it occurs only for arithmetic surfaces. 
  Numerical experiments and heuristic
arguments suggest that some non-arithmetic surfaces also have EGMM, with a smaller
exponent \cite{BGGS97, BS04}, but rigorous examples were missing until \cite{BCDTP}.

\subsection{Semi-arithmetic groups and modular embeddings}

The surfaces treated in \cite{BCDTP} are quotients by \emph{semi-arithmetic} Fuchsian
groups, a class introduced by Schmutz Schaller and Wolfart \cite{SSW} that contains the
arithmetic groups. 
  Precise definitions are in Section \ref{secprelim}. Here is the idea. 
For a Fuchsian group $\Gamma$ of finite covolume, let $K$ be the field generated by the
traces of the squares of its elements, the \emph{invariant trace field}. 
  The group
$\Gamma$ is \emph{semi-arithmetic} if $K$ is a totally real number field and these
traces are algebraic integers. 
 Examples are the arithmetic groups, such as $\PSL_2(\Z)$ 
and the groups defined by quaternion algebras, and all triangle groups 
\cite{Tak77}.
  By Takeuchi characterization \cite{Tak75}, a semi-arithmetic group is
arithmetic exactly when, for every embedding $\sigma\colon K\to\R$ other than the
identity, the Galois conjugate traces $\sigma(\tr\gamma)$ remain bounded,   
they belong to $[-2,2]$. 
  In a general semi-arithmetic group some of these conjugates are unbounded.
The number $r$ of real embeddings of $K$, the identity included, for which the
conjugate traces are unbounded is called the \emph{arithmetic dimension}. 
 Thus, $r=1$ 
exactly for arithmetic groups, and $r=2$ is the first non-arithmetic case. Besides its
action on $\Hy$, the group has exactly one further unbounded Galois conjugate action on
a hyperbolic plane.

A \emph{modular embedding} relates these two actions. 
It is a holomorphic (or antiholomorphic) 
map $\Psi\colon\Hy\to\Hy$ with $\Psi(\gamma z)=\gamma^{\sigma}\Psi(z)$,
where $\gamma\mapsto\gamma^\sigma$ is the conjugate action.
 Equivalently,
$z\mapsto(z,\Psi(z))$ embeds $\Gamma\backslash\Hy$ as a curve in a quotient of
$\Hy\times\Hy$ by an arithmetic lattice, a variety of Hilbert modular type. 
  The existence of a modular embedding is a strong geometric condition, and groups with a
modular embedding that are neither arithmetic nor commensurable with triangle groups
are not easy to produce. The first such examples were found by McMullen \cite{Mc} 
(they are non-cocompact). 

\subsection{The theorem of Belolipetsky et al. and the question addressed here} 

The modular embedding makes EGMM provable. 
 By the Schwarz-Pick lemma
 a modular embedding of a cocompact group contracts the hyperbolic metric. 
 Thus, the length
of the conjugate geodesic is smaller than that of the geodesic by a definite factor,
$\ell(\gamma^\sigma)\le(1-\delta)\,\ell(\gamma)$. 
  This leads the conjugate traces
$\sigma(\tr\gamma)$ to be small. 
 Since the norm of a nonzero algebraic integer is at
least one, the traces of different closed geodesics cannot be too densely packed. 
 Hence, $N'(\ell)$ is exponentially smaller than $N(\ell)$, which is EGMM. 
 Arithmetic dimension
two is used so that only one conjugate has to be controlled. 
This is the content of the
following theorem of \cite{BCDTP}.

\begin{theorem}
\label{thmBCDTP}

Every semi-arithmetic Fuchsian group of arithmetic dimension at most two that admits
a modular embedding has EGMM.

\end{theorem}

Thus, to apply Theorem \ref{thmBCDTP} to a given group one has to check three 
things: that the group is semi-arithmetic, that its arithmetic dimension is at most
two, and that it admits a modular embedding.
  The groups known to satisfy all of these
conditions are the following \cite{BCDTP}.
  All triangle groups are semi-arithmetic
\cite{Tak77} and admit modular embeddings \cite{CW90}. 
 Only finitely many of them have
a given arithmetic dimension \cite{NV17}, and $164$ have arithmetic dimension two,
$148$ of them cocompact. 
 The second family consists of the Veech groups constructed by
McMullen \cite{Mc}, see \cite{Vee89}, infinitely many commensurability classes, all
non-cocompact. 
  The cocompact case is the one of main interest for quantum chaos,
 since the spectrum of the Laplacian of a compact surface is purely discrete. Up to
commensurability, however, the only cocompact examples to which Theorem \ref{thmBCDTP}
was known to apply are triangle groups. The question is therefore whether there are
other cocompact groups, not commensurable with triangle groups, that satisfy the three
conditions.

\subsection{Stover groups and the purpose of this paper}

Such groups were produced by Stover \cite{Stover}. 
He proves that if a finite-volume
quotient of the complex hyperbolic plane contains a finite-area totally geodesic
complex curve, then the Fuchsian group of the curve has a modular embedding (see
Theorem \ref{thmStover} below). 
  Applying this to the non-arithmetic complex hyperbolic
lattices of Deraux, Parker and Paupert \cite{DPP}, 
 the author obtains cocompact Fuchsian groups 
with modular embeddings that are not commensurable with triangle groups, of
signatures $(0;2,10,10,10)$, $(0;2,4,4,8)$ and $(0;2,3,3,4)$. 
 However, \cite{Stover} 
does not discuss EGMM, and it does not determine the arithmetic dimension of these
groups. 
 Thus, it does not follow from \cite{Stover} that Theorem \ref{thmBCDTP} 
applies to them. Of the three conditions of that theorem, \cite{Stover} provides the
modular embedding (and cocompactness).
  Semi-arithmeticity of the groups themselves
(as opposed to the ambient complex hyperbolic lattice) and the arithmetic dimension
are not established there.

\smallskip
 \textbf{Purpose of this paper.} The purpose of this paper is to show that two
of Stover groups, $\Gamma_8$ and $\Gamma_{12}$ (the groups of signatures
$(0;2,4,4,8)$ and $(0;2,3,3,4)$), satisfy the conditions of Theorem \ref{thmBCDTP}, and
hence have EGMM. 
  More precisely, we prove the two conditions that are missing, namely
that the groups are semi-arithmetic 
(we determine the invariant trace fields, 
$\Q(\sqrt2,\sqrt7)$ and $\Q(\sqrt3,\sqrt7)$, 
 and prove that the traces are algebraic
integers) and that their arithmetic dimension is exactly two. 
 The modular embedding is
taken from \cite{Stover}. We also show that $\Gamma_8$ and $\Gamma_{12}$ are not
commensurable with any arithmetic group, triangle group or Veech group, nor with each
other, so that they are genuinely new examples for Theorem \ref{thmBCDTP}: cocompact,
not commensurable with triangle groups, and with the required properties.

\smallskip
 \textbf{Why we consider these two groups.} 
The choice is not arbitrary and it is  dictated by the theorem. 
  The three groups of \cite{Stover} come from the same construction with
$p=5$, $8$, $12$ and all have an invariant trace field of degree four,
  so that the arithmetic
dimension is the number of unbounded embeddings among four. We show that for
$p=8$, $12$ exactly two embeddings are unbounded, while for the group of signature
$(0;2,10,10,10)$ ($p=5$) three are unbounded (Section \ref{secp5}), which puts that
group outside the scope of Theorem \ref{thmBCDTP}. 
 So $\Gamma_8$ and $\Gamma_{12}$ are
 the groups of this construction to which the theorem applies. They also
illustrate that arithmetic dimension two occurs with an invariant trace field of degree
four, i.e., with two further bounded conjugates.
  Finally, the method 
(the arithmetic dimension is read off from the signatures of the Galois conjugates 
of the Hermitian form defining the complex hyperbolic lattice, restricted to the plane 
of the complex geodesic) is not special to these groups, 
 though we do not pursue other lattices here.
For groups of larger arithmetic dimension see \cite{Z, Z0}.

\subsection{The groups}

Let us describe the groups. 
The lattice $\Lambda_p$ is a discrete group of symmetries of
the complex hyperbolic plane, the unit ball in $\C^2$ with its Bergman metric.
 This ball
contains totally geodesic copies of the hyperbolic plane (complex geodesics). The subgroup
of $\Lambda_p$ that preserves one of them acts on it as a Fuchsian group, 
and this is the group $\Gamma_p$. 
   For $p=8$ it is the orbifold group of a sphere with four cone 
points of orders $2$, $4$, $4$, $8$, and for $p=12$ one with cone points of orders 
$2$, $3$, $3$, $4$. 
  Explicitly, for $p\in\{8,12\}$ let 
$\Lambda_p=\langle R_1,J\rangle\subset\SU(H)\cong\SU(2,1)$ 
be the lattice $S(p,\bar\sigma_4)$ of Deraux, Parker and Paupert \cite{DPP} in the
presentation of \cite{Stover}, where the groups $\Gamma_1$, $\Gamma_2$ of \cite{Stover}
are defined by ``literally no change to the definitions'' used for $p=5$, except that
$u=e^{2\pi i/15}$ is replaced by $u=e^{2\pi i/3p}$. 
  Namely, (see Section \ref{secgroups}), 
 let $\hat\Gamma_p=\langle a,b,c\rangle\subset\Lambda_p$ be the
subgroup generated by the elements $a$, $b$, $c$ defined there. 
 It preserves the complex
geodesic $L=\mathbb P(e_1^\perp)$, and $\Gamma_p\subset\PU(1,1)\cong\PSL_2(\R)$ is the
group of isometries of $L$ induced by $\hat\Gamma_p$. This is the group denoted $\Gamma$
in \cite{Stover}. Set $K_8=\Q(\sqrt2,\sqrt7)$ and $K_{12}=\Q(\sqrt3,\sqrt7)$.

\subsection{Preliminaries from the literature}

We use the following results of the previous literature:

($P_1$): $\Lambda_p$ is a lattice in $\PU(H)$ \cite{DPP};

($P_2$): $\Gamma_p$ is a cocompact lattice in $\PSL_2(\R)$. This is asserted in
\cite{Stover}, with signature $(0;2,4,4,8)$ for $p=8$ and $(0;2,3,3,4)$ for $p=12$;
the proof there refers to Deraux \cite{Deraux} for the signatures;

($P_3$): Theorem \ref{thmBCDTP} in the form of Theorem \ref{thmBCDTP-cocompact},
\cite{BCDTP};

($P_4$): Stover theorem on modular embeddings of totally geodesic curves 
\cite{Stover}, cited in Theorem \ref{thmStover} (see the explanation in Lemma
\ref{lemmodular}).

\subsection{The main result}

\begin{theorem}
\label{thmmain}
Let $p\in\{8,12\}$.

\begin{enumerate}

\item[(i)] \emph{The algebra:} the generators $a$, $b$, $c$, $d$ have projective orders
$4$, $4$, $2$, $8$, $p=8$,
 respectively $3$, $3$, $2$, $4$, $p=12$, on $e_1^\perp$.
 The group $\Gamma_p$ is discrete in $\PSL_2(\R)$ assuming ($P_1$).
Its invariant trace field is $K_p$, which is totally real of degree $4$, and the traces
of $\Gamma_p^{(2)}$ are algebraic integers.

\item[(ii)] \emph{Arithmetic dimension:} exactly two embeddings of $K_p$ into
$\R$ have unbounded trace sets on $\Gamma_p^{(2)}$: the identity and
$\sigma_8\colon(\sqrt2,\sqrt7)\mapsto(-\sqrt2,-\sqrt7)$,
$\sigma_{12}\colon(\sqrt3,\sqrt7)\mapsto(-\sqrt3,\sqrt7)$.

\item[(iii)] Assume ($P_2$). Then $\Gamma_p$ is a cocompact semi-arithmetic Fuchsian group
of arithmetic dimension two. In particular, it is non-arithmetic. It is not commensurable
with any arithmetic group, any triangle group, or any Veech group, and $\Gamma_8$ and
$\Gamma_{12}$ are not commensurable with each other.

\item[(iv)] Assume ($P_1$), ($P_2$) and ($P_3$). Then $\Gamma_p$ has a modular embedding
and has EGMM.

\end{enumerate}
\end{theorem}

 Parts (i) and (ii) establish the two missing conditions of Theorem 
\ref{thmBCDTP} (semi-arithmeticity and arithmetic dimension two) and are proved here
without any use of the cited literature, except that discreteness uses ($P_1$). 
 Part (iii) adds that the examples are new, and uses ($P_2$). 
 Part (iv) combines these with the 
modular embedding of \cite{Stover} and Theorem \ref{thmBCDTP} to obtain EGMM, and uses
($P_1$)-($P_4$). 
 In particular, cocompactness of $\Gamma_p$ is taken from
\cite{Stover}, whose proof is only sketched there. It is not proved here.

\subsection{Known previously and our new results}

The cocompactness, the signatures and the existence of the modular embeddings are due to
Stover (building on \cite{DPP, Deraux}). 
 The theorem that modular embeddings and
arithmetic dimension at most two imply EGMM is due to Belolipetsky et al.
  The new results in this paper are: 
 the determination of the invariant trace fields and of the
arithmetic dimension, parts (i)-(ii) of Theorem \ref{thmmain};
 the integrality of the traces in (i);
  the non-commensurability statements in (iii); 
 the derivation of the modular embedding for $\Gamma_p$ from ($P_1$), ($P_2$) 
and Stover theorem (Lemma \ref{lemmodular});
  the consequence (iv); 
  and Proposition \ref{propweak}, which shows that 
holomorphy of the modular embedding is not needed in the argument of \cite{BCDTP}: 
  a strictly contracting equivariant Lipschitz map suffices. 
 To our knowledge neither the
arithmetic dimension of these groups nor their relevance for EGMM has been stated before. 
 the sources consulted were \cite{BCDTP} (in particular its Section 4) and
\cite{Stover}.

The arithmetic dimension is determined by a finite computation in a cyclotomic field 
 (the signatures of Galois conjugates of a Hermitian form, and a few trace values). 
We carry it out in exact arithmetic, with all signs certified by interval arithmetic or by 
Sturm counts, with a second, independent implementation, and with closed formulas that
can be checked. The details are given in Appendix \ref{apprepro}.

\subsection{Plan of the paper}

Section \ref{secprelim} fixes conventions and gives the precise definitions of
semi-arithmetic groups, arithmetic dimension and modular embeddings. 
 Section \ref{secgroups} defines the groups, states the results that we use, 
 and derives the modular embedding. 
 Sections \ref{secfield}-\ref{secdim} compute the invariant trace 
field and the arithmetic dimension, Section \ref{seccomm} treats commensurability,
Section \ref{secEGMM} derives EGMM, 
 Section \ref{secweak} gives the Lipschitz version of
the analytic input, and Section \ref{secp5} treats the case $p=5$, which belongs outside 
the scope of Theorem \ref{thmBCDTP}. 
 Appendix \ref{apprepro} describes the computations
and Appendix \ref{appstover} compares our formulas with those of \cite{Stover}.

\section{Preliminaries}
\label{secprelim}

\subsection{Trace conventions}
\label{sectrace}

For a complex number $z$ we write $\cj z$ for its complex conjugate, 
and for a matrix $M$ we write $M^*=\cj M^{\,T}$ for the conjugate transpose, 
so that $\tr(M^*)=\cj{\tr M}$.

Let $\Gamma\subset\PSL_2(\R)$ (or $\PU(1,1)$). For $\gamma\in\Gamma$ and any matrix 
representative $M\in\mathrm{GL}_2(\C)$ set 
\[
x(\gamma)=\frac{\tr(M)^2}{\det M}.
\]
This does not depend on the representative (scalars cancel). 
 If $M\in\SL_2$, then $x(\gamma)=\tr(M)^2$, $\tr(M^2)=x(\gamma)-2$ and 
$\tr\Ad(M)=x(\gamma)-1$, where $\Ad$ is the adjoint representation on $\mathfrak{sl}_2$. 
 Write $\Gamma^{(2)}$ for the subgroup generated by the squares $\gamma^2$ of all elements 
$\gamma\in\Gamma$. In what follows, we distinguish three types of objects: 

\begin{enumerate}

\item[($C_1$)] the traces of $\SL_2$-lifts of elements of $\Gamma$ or of $\Gamma^{(2)}$, 
defined up to sign;

\item[($C_2$)] the projectively defined numbers $x(\gamma)$, $\gamma\in\Gamma$;

\item[($C_3$)] the invariant trace field $K=\Q(\tr\Gamma^{(2)})$, which equals 
$\Q(\tr\Ad\Gamma)=\Q(x(\gamma):\gamma\in\Gamma)$.  
It is a commensurability invariant \cite{MR03}. 

\end{enumerate}

They are related by $(\tr\delta)^2=x(\delta)$ for $\delta\in\Gamma$ and an $\SL_2$-lift. 
Consequently, (a) $\tr\delta$ is an algebraic integer if and only if $x(\delta)$ is; 
(b) for a real embedding $\sigma$ of $K$, the set 
$\{\sigma(\tr\delta):\delta\in\Gamma^{(2)}\}$ is bounded if and only if 
$\{\sigma(x(\delta)):\delta\in\Gamma^{(2)}\}$ is bounded, 
with irrelevant choice of the sign. All integrality and boundedness statements below 
are proved for $x$ and transferred to traces by (a) and (b); at each such step we say which 
of the three objects is meant. 

\begin{lemma}
\label{lemreal}

Let $G$ be a nondegenerate hermitian $2\times2$ matrix and $M$ a matrix with $M^*GM=G$,
 and set $t=\tr M$, $d=\det M$, $x=t^2/d$. Then 

\begin{enumerate}

\item[(a)] $|d|=1$ and $x$ is real;

\item[(b)] if $G$ is definite, then $x\in[0,4]$ for every such $M$;

\item[(c)] if $x>4$, then $x(M^n):=\tr(M^n)^2/\det(M^n)\to\infty$ as $n\to\infty$.

\end{enumerate}
\end{lemma}

\begin{proof}
(a) Taking determinants in $M^*GM=G$ gives $\cj d\,d\det G=\det G$, 
thus $|d|=1$ and $\cj d=1/d$. From $M^*GM=G$ we also get $M^{-1}=G^{-1}M^*G$, hence
\[
\tr(M^{-1})=\tr(G^{-1}M^*G)=\tr(M^*)=\cj t.
\]
For a $2\times2$ matrix, $\tr(M^{-1})=t/d$. Therefore, $\cj t=t/d$. Then
\[
\cj x=\frac{\cj t^{\,2}}{\cj d}=\frac{(t/d)^2}{1/d}=\frac{t^2}{d}=x,
\]
thus $x$ is real. 

(b) If $G$ is definite, $M$ is unitary for a positive definite hermitian form, 
 thus its eigenvalues $\nu_1$, $\nu_2$ are unimodular and 
$x=2+\nu_1/\nu_2+\nu_2/\nu_1\in[0,4]$. 

(c) With eigenvalues $\nu_1$, $\nu_2$ and $r=\nu_1/\nu_2$ we have $x(M^n)=2+r^n+r^{-n}$. 
If $x>4$, then $r+r^{-1}=x-2>2$, thus $r$ is a positive real number different from $1$,   
and $r^n+r^{-n}\to\infty$.
\end{proof}

\subsection{Semi-arithmetic groups, arithmetic dimension, modular embeddings}

We use the following definition taken from \cite{SSW, BCDTP}.  

\begin{definition}
\label{defsemi}

A Fuchsian group $\Gamma$ of finite covolume is \emph{semi-arithmetic} if $K$ is totally 
real and the traces of $\Gamma^{(2)}$ are algebraic integers. For a subgroup 
$\Gamma\subset\PSL_2(\R)$ whose invariant trace field $K$ is a number field, 
the \emph{arithmetic dimension} is the number $r$ of real embeddings 
$\sigma\colon K\to\R$, including the identity, for which the set 
$\sigma(\tr\Gamma^{(2)})$ is unbounded.
\end{definition}

\begin{remark}
\label{remtakeuchi}
Takeuchi characterization \cite{Tak75} (see \cite{BCDTP}): 
a Fuchsian group $\Gamma$ of finite covolume is arithmetic if and only if $K$ is a number
 field, the traces of $\Gamma^{(2)}$ are algebraic integers, 
and $\sigma(\tr\Gamma^{(2)})\subset[-2,2]$ for every real embedding 
$\sigma\neq\mathrm{id}$ of $K$. In particular, an arithmetic group is semi-arithmetic with 
$r=1$. Being arithmetic is invariant under commensurability,
 by the definition of arithmetic Fuchsian groups as groups commensurable with groups derived 
from quaternion algebras. For $r=1$ the modular embedding is the identity map,  
 or its complex conjugate. In this paper we deal with $r=2$ case. 
\end{remark}

Let $r=2$ and let $\sigma\ne\mathrm{id}$ be the second unbounded embedding. 
  Following \cite{BCDTP}, there is a representation $\gamma\mapsto\gamma^\sigma$ of 
$\Gamma^{(2)}$ in $\PSL_2(\R)$, the second component of $\rho\circ\rho_1^{-1}$ for 
the quaternionic embedding $\rho$, such that $\gamma^\sigma$ has trace and norm the 
$\sigma$-conjugates of those of $\gamma$. 

In \cite{BCDTP} we find 

\begin{definition}
\label{defmodular} 
A \emph{modular embedding} of $\Gamma$, for $r=2$, is a holomorphic or antiholomorphic map 
$\Psi\colon\Hy\to\Hy$ with $\Psi(\gamma z)=\gamma^\sigma\Psi(z)$ for all $z\in\Hy$ and 
$\gamma\in\Gamma^{(2)}$. In \cite{BCDTP} the pair $(\mathrm{id},\Psi)$ is taken as a map to
 $\pm\Hy\times\pm\Hy$. 
\end{definition}

Uniqueness of the conjugate representation is given by 

\begin{lemma}
\label{lemconj}
Let $\Gamma_1$ be a group and $\rho$, $\rho'\colon\Gamma_1\to\PGL_2(\R)$ representations 
with Zariski dense images and $x(\rho(\gamma))=x(\rho'(\gamma))$ for all $\gamma\in\Gamma_1$. 
 Then $\rho'=h\rho h^{-1}$ for some $h\in\PGL_2(\R)$. Consequently, if $\Psi$ is a modular 
embedding for $\rho$, then $h\circ\Psi$ is a modular embedding for $\rho'$ 
 (holomorphic or antiholomorphic according to whether $h$ preserves  
orientation\textup). The same holds for any finite-index subgroup of $\Gamma_1$.
\end{lemma}

\begin{proof}

Identify $\PGL_2(\C)$ with $\mathrm{SO}(3,\C)=\Ad(\PGL_2(\C))$ acting on 
$\mathfrak{sl}_2(\C)$. $\Ad$ is injective. A Zariski dense subgroup of $\PGL_2(\R)$ is Zariski 
dense in $\PGL_2(\C)$, and a finite-index subgroup of a Zariski dense subgroup is again 
Zariski dense because $\PGL_2$ is connected. Hence, $\Ad\circ\rho$ and $\Ad\circ\rho'$ are 
irreducible complex representations on $\C^3$. Their characters are 
$\gamma\mapsto x(\rho(\gamma))-1$ and $\gamma\mapsto x(\rho'(\gamma))-1$, which coincide. 
 Irreducible representations with equal characters are equivalent, thus there is 
$T\in\mathrm{GL}_3(\C)$ with $T\,\Ad\rho(\gamma)\,T^{-1}=\Ad\rho'(\gamma)$.
  Conjugation by $T$ maps the Zariski closure $\mathrm{SO}(3,\C)$ of the image of $\Ad\rho$ 
onto the Zariski closure of the image of $\Ad\rho'$, which is also $\mathrm{SO}(3,\C)$. 
  Thus $X\mapsto TXT^{-1}$ is an algebraic automorphism of $\mathrm{SO}(3,\C)\cong\PGL_2(\C)$. 
Every algebraic automorphism of $\PGL_2(\C)$ is inner, thus there is $h\in\PGL_2(\C)$ with 
$TXT^{-1}=\Ad(h)X\Ad(h)^{-1}$ for all $X\in\mathrm{SO}(3,\C)$. Then $\Ad(h)^{-1}T$ commutes 
with the irreducible group $\mathrm{SO}(3,\C)$, hence is a scalar by Schur lemma, 
and $\rho'(\gamma)=h\rho(\gamma)h^{-1}$ since $\Ad$ is injective. 
 Since $\rho$, $\rho'$ are real, complex conjugation gives $\rho'=\cj h\rho\cj h^{-1}$,  
thus $h^{-1}\cj h$ centralizes the Zariski dense image of $\rho$ and is therefore trivial, 
the center of $\PGL_2(\C)$ being trivial. Thus $h=\cj h$. An element of $\PGL_2(\C)$ fixed by 
complex conjugation lies in $\PGL_2(\R)$ by Hilbert Theorem 90 applied to 
$1\to\C^\times\to\mathrm{GL}_2\to\PGL_2\to1$. The statement on $h\circ\Psi$ is immediate.
\end{proof}

  Bounded traces and relative compactness are described by  
\begin{lemma}
\label{lembdd}

Let $\Gamma_1\subset\PSL_2(\R)$ be a Zariski dense subgroup. Then the set of absolute values 
of traces of $\SL_2$-lifts of elements of $\Gamma_1$ is bounded if and only if $\Gamma_1$ 
is relatively compact in $\PSL_2(\R)$. If $\Gamma_0\subset\Gamma_1$ has finite index, 
then $\Gamma_0$ is Zariski dense, and $\Gamma_0$ is relatively compact if and only if 
$\Gamma_1$ is.
\end{lemma}

\begin{proof}

Let $\tilde\Gamma_1\subset\SL_2(\R)$ be the preimage of $\Gamma_1$. Its Zariski closure is a 
closed subgroup of $\SL_2$ mapping onto the Zariski closure $\PSL_2$ of $\Gamma_1$, 
hence of dimension $3$, thus equal to the connected group $\SL_2$. If the linear span of 
$\tilde\Gamma_1$ in $M_2(\R)$ were a proper subspace $V$, then 
$\SL_2=\overline{\tilde\Gamma_1}\subset V$, which is not true since $\SL_2$ spans $M_2(\R)$.
 Thus, we can choose $g_1$, $\dots$, $g_4\in\tilde\Gamma_1$ forming a basis of $M_2(\R)$. 
 The trace form $B(X,Y)=\tr(XY)$ is nondegenerate on $M_2(\R)$, thus the matrix 
 $(B(g_i,g_j))_{i,j}$ is invertible. Suppose $|\tr\gamma|\le C$ for all 
$\gamma\in\tilde\Gamma_1$. Writing $\gamma=\sum_ic_ig_i$ we get 
$\tr(\gamma g_j)=\sum_ic_iB(g_i,g_j)$, and $|\tr(\gamma g_j)|\le C$ since 
$\gamma g_j\in\tilde\Gamma_1$. 
  Hence, the coefficient vector $(c_i)$ is bounded uniformly 
in $\gamma$. Thus, $\tilde\Gamma_1$ is a bounded subset of $M_2(\R)$ and $\Gamma_1$ 
is relatively compact. Conversely, traces are continuous, hence bounded on relatively compact 
sets. A finite-index subgroup of a Zariski dense subgroup is Zariski dense sice $\PSL_2$ 
is connected. If $\Gamma_0$ has finite index in $\Gamma_1$, then $\Gamma_1$ is a finite union 
of cosets $g\Gamma_0$, so it is relatively compact if $\Gamma_0$ is. 
 The converse is trivial. 
\end{proof}

We use Lemmas \ref{lemconj} and \ref{lembdd} to identify the several realizations of 
``$\Gamma^\sigma$'': (1) the representation of \cite{BCDTP}; 

(2) the representation obtained in Section \ref{secgroups} below by applying a Galois 
automorphism to the matrices of $\hat\Gamma_p$ and restricting to $e_1^\perp$; 

(3) the Galois conjugate $\Gamma^\sigma$ of \cite{Stover}, which is obtained from the lattice 
by applying an extension of $\sigma$ to the matrix entries and restricting to the conjugate of
 $L$. 

For (1), Zariski density of the image follows from \cite{BCDTP}.  
 Density of $\Gamma^{(2)}$ in $\SL_2(\R)^2$, which implies density of the projection to each
 factor. Note that $x(\gamma^\sigma)=\sigma(x(\gamma))$ since $\gamma^\sigma$ 
has trace and norm equal to the $\sigma$-conjugates of those of $\gamma$, the norm of 
$\gamma\in\Gamma^{(2)}\subset A^1$ being $1$. For (2) and (3), 
Zariski density holds since the Zariski closure of a Galois conjugate of a Zariski 
dense subgroup is the Galois conjugate of the closure, i.e., everything, and the $x$-values 
are $\sigma(x(\gamma))$.
  By Lemma~\ref{lemconj} the three representations agree up to $\PGL_2(\R)$-conjugation.   
The existence of a modular embedding does not depend on the choice among them. 
By Lemma \ref{lembdd}, the Galois conjugate group is unbounded in the sense of \cite{Stover},  
 not relatively compact, if and only if the trace set $\sigma(\tr\Gamma^{(2)})$ is unbounded 
in the sense of Definition \ref{defsemi}. 

\subsection{The statements known from the literature}

In {\cite{BCDTP}} one finds 

\begin{theorem}
\label{thmBCDTP-cocompact}

Let $\Gamma\subset\PSL_2(\R)$ be a cocompact semi-arithmetic Fuchsian group in the sense of 
Definition \ref{defsemi} with arithmetic dimension $r\le 2$, and if $r=2$ assume that $\Gamma$
 admits a modular embedding in the sense of Definition \ref{defmodular}. Then there are 
$c$, $\delta'>0$ with $\langle g(\ell)\rangle\ge c\,e^{\delta'\ell}/\ell$ for all large 
$\ell$. In particular, $\Gamma$ has EGMM. 
\end{theorem}

Then in Stover \cite{Stover} is formulated  

\begin{theorem}
\label{thmStover} 

Let $\Gamma\backslash\mathbb B^1$ be a finite-volume orbifold which immerses as a totally 
geodesic curve in a finite-volume complex hyperbolic $2$-orbifold. Then $\Gamma$ has a modular
 embedding. 
\end{theorem}

Here, according to the definition given in \cite{Stover}, this means the following. 
 The adjoint trace field of $\Gamma$ is a totally real number field. 
 For each real embedding $\sigma$ of it for which the Galois conjugate $\Gamma^\sigma$ 
is unbounded is a holomorphic or antiholomorphic map 
$\varphi^\sigma\colon\mathbb B^1\to\mathbb B^1$ with 
$\varphi^\sigma(\gamma z)=\gamma^\sigma\varphi^\sigma(z)$ for all $\gamma\in\Gamma$ and 
$z\in\mathbb B^1$. 
 The construction of the curve and of $\Gamma^\sigma$ is the one of 
\cite{Stover}. $\Gamma$ is the group induced on the disc by the stabilizer in the lattice 
of the totally geodesic disc. $\Gamma^\sigma$ is obtained by applying an extension of  
$\sigma$ to the matrix entries and restricting to the conjugate disc.

\subsection{Invariant trace fields of triangle groups}

The next lemma belongs to Takeuchi \cite{Tak77} (see also \cite{MR03}). 

\begin{lemma}
\label{lemtriangle}

The invariant trace field of the triangle group $\Delta(a,b,c)$ 
($a$, $b$, $c\in\{2,3,\dots\}\cup\{\infty\}$, $\frac1a+\frac1b+\frac1c<1$) is
$\Q\Bigl(\cos\tfrac{2\pi}{a},\ \cos\tfrac{2\pi}{b},\ \cos\tfrac{2\pi}{c},\ 
\cos\tfrac{\pi}{a}\cos\tfrac{\pi}{b}\cos\tfrac{\pi}{c}\Bigr)$,  
with the convention $\cos(\pi/\infty)=\cos(2\pi/\infty)=1$. 
In particular, it is contained in $\Q(\zeta_{2N})$, where $N$ is the least common multiple 
of the finite entries among $a$, $b$, $c$, and $N=1$ if there are none. 
\end{lemma}

\section{The groups}
\label{secgroups}

\subsection{The field and its automorphisms}

Let $n=3p$, $\zeta=e^{2\pi i/n}$ and $E_p=\Q(\zeta,\sqrt{-7})$, with $\sqrt{-7}=i\sqrt7$.
 It is represented as $\Q[x,s]/(\Phi_n(x),\,s^2+7)$ with $\zeta=x$ and $\sqrt{-7}=s$, where
$\Phi_n$ is the $n$-th cyclotomic polynomial. 
 $[E_p:\Q]=2\varphi(n)=16$ for $p=8$ and $24$ for $p=12$, since $7\nmid n$. 
 Its Galois group consists of the automorphisms 
\[
\theta_{k,\epsilon}\colon\ \zeta\mapsto\zeta^k,\ 
\sqrt{-7}\mapsto\epsilon\sqrt{-7},\qquad \gcd(k,n)=1,\ \epsilon=\pm1, 
\]
and complex conjugation is $\theta_{-1,-1}$. 
 Since $E_p$ is abelian over $\Q$, every $\theta$ commutes with complex conjugation. 
 Set $u=\zeta$, and note 
$\sqrt2=u^3+u^{-3}$, for $p=8$, $\sqrt3=u^3+u^{-3}$, for $p=12$, $\sqrt7=-u^{n/4}\sqrt{-7}$.  
Hence, for $k$ automatically odd, 
$\theta_{k,\epsilon}(\sqrt7)=-\epsilon(-1)^{(k+1)/2}\sqrt7$. 
For $p=8$, $\theta_{k,\epsilon}(\sqrt2)=2\cos(\pi k/4)$, which is $\sqrt2$ 
if $k\equiv\pm1\pmod 8$ and $-\sqrt2$ if $k\equiv\pm3\pmod 8$. 
For $p=12$, $\theta_{k,\epsilon}(\sqrt3)=2\cos(\pi k/6)$, which is $\sqrt3$ 
if $k\equiv\pm1\pmod{12}$ and $-\sqrt3$ if $k\equiv\pm5\pmod{12}$. 
This gives the restriction of every $\theta$ to $K_p$, i.e., to one of the four real 
embeddings $(\pm\sqrt2,\pm\sqrt7)$, respectively $(\pm\sqrt3,\pm\sqrt7)$. 

\subsection{The matrices}

With $\tau=-\tfrac{1+\sqrt{-7}}2$, $\alpha=2-u^3-\bar u^3$, $\beta=(\bar u^2-u)\tau$, set 
\[
R_1=\begin{pmatrix}u^2&\tau&-u\bar\tau\\0&\bar u&0\\0&0&\bar u\end{pmatrix},\qquad
J=\begin{pmatrix}0&0&1\\1&0&0\\0&1&0\end{pmatrix}, \quad  
H=\begin{pmatrix}\alpha&\beta&\bar\beta\\\bar\beta&\alpha&\beta\\\beta&\bar\beta&\alpha\end{pmatrix},
\]
$R_2=JR_1J^{-1}$, $R_3=J^{-1}R_1J$, and
\[
a=(R_1R_2)^2,\quad b=(R_1R_3)^2,\quad c=R_2R_3R_2^{-1}(R_1J)^2,\quad d=(abc)^{-1}.
\]
Let $\Lambda_p=\langle R_1,J\rangle$ and $\hat\Gamma_p=\langle a,b,c\rangle\subset\Lambda_p$,  
 note  that $d\in\hat\Gamma_p$. All of these matrices have entries in the ring of integers of 
$E_p$, $\tau$ is a root of $X^2+X+2$, and determinant $1$, 
thus $\Lambda_p\subset\SL_3(\mathcal O_{E_p})$.

The identities are determined by 

\begin{lemma}
\label{lemidentities} 

For $p\in\{8,12\}$ the following hold in $E_p$.

\begin{enumerate}[label=(\alph*)]

\item[(a)] $H$ is hermitian, $R_1^*HR_1=H$ and $J^*HJ=H$. Hence, $\Lambda_p\subset\SU(H)$. 

\item[(b)] $a$, $b$, $c$, $d$ commute with $R_1$, preserve $H$, and map $e_1$ to a multiple 
of itself.  Hence, they preserve $e_1^\perp=\{v:e_1^*Hv=0\}$. 

\item[(c)] $|\beta|^2=2\alpha$, and with the basis $v_a=(-\beta,\alpha,0)^T$, 
$v_b=(-\bar\beta,0,\alpha)^T$ of $e_1^\perp$ the Gram matrix of $H$ is 
$G=\alpha\begin{pmatrix}\alpha^2-2\alpha&\alpha\beta-\bar\beta^2\\ 
\overline{\alpha\beta-\bar\beta^2}&\alpha^2-2\alpha\end{pmatrix}$, and 
$\det G=\alpha^3\det H$.

\item[(d)] The matrices of $a$, $b$, $c$, $d$ on $e_1^\perp$ in the basis $(v_a,v_b)$, 
denoted $M_a$, $\dots$, $M_d$, have entries in $E_p$. Their projective orders are 
$4$, $4$, $2$, $8$ for $p=8$ and $3$, $3$, $2$, $4$ for $p=12$, 
that is, $M^m$ is scalar for $m$ a multiple of these numbers. 
Moreover, $M_aM_bM_cM_d=M_{abcd}$ is the identity. This is true by the definition of $d$. 

\end{enumerate}
\end{lemma}

\begin{proof}
These are finite identities in $E_p=\Q[x,s]/(\Phi_n,s^2+7)$, verified by computer 
algebra (Appendix \ref{apprepro}). (c) can also be checked by explicitly: 
$Hv_a=(0,\alpha^2-|\beta|^2,\alpha\bar\beta-\beta^2)^T$ and similarly for $v_b$, 
and $\det H=\alpha^3+\beta^3+\bar\beta^3-3\alpha|\beta|^2$ for the circulant $H$. 
Moreover, $|\beta|^2=|\bar u^2-u|^2|\tau|^2=2\alpha$ since 
$|\bar u^2-u|^2=2-u^3-\bar u^3=\alpha$ and $|\tau|^2=2$. 
The projective order test is described in Appendix \ref{apprepro}.  
\end{proof}

\begin{remark} One can find projective orders.  
Once the blocks are known to belong to $\mathrm U(G)$ and $x\in[0,4)$, the projective orders 
follow from the values of $x$ in Appendix \ref{apprepro}. 
 An element of $\mathrm U(G)$ with $x<4$ real is elliptic, with eigenvalue ratio 
$e^{\pm i\phi}$ and $x=2+2\cos\phi$. The values $x=2$, $0$, $2+\sqrt2$, 
for $a$, $c$, $d$ and $p=8$ give $\phi=\pi/2$, $\pi$, $\pi/4$, i.e., 
orders $4$, $2$, $8$. The values $x=1$, $2$ for $a$, $d$ and $p=12$ 
give $\phi=2\pi/3$, $\pi/2$, i.e., orders $3$, $4$. 
\end{remark}

Let $\Gamma_p\subset\PU(1,1)$ be the image of $\hat\Gamma_p$ under restriction 
to $e_1^\perp$ identified with $\PSL_2(\R)$ since $H|_{e_1^\perp}$ has signature $(1,1)$, see 
Section \ref{secdim}. 
 For $\gamma\in\hat\Gamma_p$ the number $x(\gamma)$ denotes $x$ of its block 
$M\in\mathrm{GL}_2(E_p)$. Then integrality and discreteness are the statements of 

\begin{proposition}
\label{propintegral}

\begin{enumerate}

\item[]

\item[(a)] For every $\gamma\in\hat\Gamma_p$ the number $x(\gamma)$ is an algebraic integer. 
Hence, the traces ($C_1$) of $\Gamma_p^{(2)}$ are algebraic integers.

\item[(b)] If $\Lambda_p$ is discrete in $\PU(H)$, then $\Gamma_p$ is discrete in 
$\PU(1,1)$ and the restriction homomorphism $\hat\Gamma_p\to\Gamma_p$ has finite kernel.

\end{enumerate}
\end{proposition}

\begin{proof}

(a) Let $\hat\gamma\in\hat\Gamma_p\subset\SL_3(\mathcal O_{E_p})$ have eigenvalue 
$\mu$ on $e_1$ and block $M$ with eigenvalues $\nu_1$, $\nu_2$ on $e_1^\perp$. 
Then $\mu\nu_1\nu_2=1$. The eigenvalues of an integral matrix are algebraic integers, 
thus $\mu$, $\nu_1$, $\nu_2$ are algebraic integers, and 
\[
x(\gamma)=\frac{(\nu_1+\nu_2)^2}{\nu_1\nu_2}=(\nu_1+\nu_2)^2\mu
\]
is one too. For $\delta\in\Gamma_p^{(2)}\subset\Gamma_p$ an $\SL_2$-lift satisfies 
$(\tr\delta)^2=x(\delta)$, thus $\tr\delta$ is an algebraic integer by (C)(a). 

(b) Let $P\subset\PU(H)$ be the stabilizer of the line $\C e_1$, a closed subgroup. 
For $g\in P$ choose a lift $\hat g\in\mathrm U(H)$. It satisfies $\hat ge_1=\mu e_1$ with 
$|\mu|=1$ since $\hat g$ preserves $H$ and $H_{11}=\alpha>0$,
 and preserves $e_1^\perp$ with block $M\in\mathrm U(G)$. 
The map $\iota\colon P\to\mathrm U(G)$, $g\mapsto M/\mu$, does not depend on the lift, 
is a continuous homomorphism, and is a bijection with continuous inverse 
$N\mapsto[\mathrm{diag}(1,N)]$. Thus, $\iota$ is an isomorphism of topological groups 
$P\cong\mathrm U(G)\cong\mathrm U(1,1)$. The restriction to $L$ is the quotient homomorphism 
$q\colon\mathrm U(G)\to\PU(G)$ by the central circle $Z$, which is proper since $Z$ is compact.
 Now $\hat\Gamma_p\subset\Lambda_p$ has discrete image in $\PU(H)$, belonging to $P$. 
Thus, $\iota(\hat\Gamma_p)$ is discrete in $\mathrm U(G)$. If $B$ is a compact neighbourhood 
of the identity in $\PU(G)$, then $q^{-1}(B)$ is compact and meets the discrete subgroup 
$\iota(\hat\Gamma_p)$ in a finite set, thus $q(\iota(\hat\Gamma_p))\cap B$ is finite. 
 Hence, $\Gamma_p=q\iota(\hat\Gamma_p)$ is discrete. The kernel of $\hat\Gamma_p\to\Gamma_p$
 is $\iota^{-1}(Z)\cap\hat\Gamma_p$, a discrete subgroup of the compact group $Z$,  
hence finite.
\end{proof}

Modular embedding for $\Gamma_p$ is given by 

\begin{lemma}
\label{lemmodular}

Assume ($P_1$) and ($P_2$). Then $\Gamma_p$ admits a modular embedding in the sense of 
Definition \ref{defmodular}, with respect to the nonidentity unbounded embedding $\sigma_p$ 
of Theorem \ref{thmdim}. More precisely, there is a Fuchsian group $\Gamma'$ with
$\Gamma_p^{(2)} \subset \Gamma_p \subset \Gamma'$, both inclusions of finite index  
to which Theorem \ref{thmStover} applies, and the map it provides restricts successively to 
$\Gamma_p$ and to $\Gamma_p^{(2)}$. 
\end{lemma}

\begin{proof}

\emph{The group $\Gamma'$:} keep the notation of Proposition \ref{propintegral} (b): 
$P\cong\mathrm U(G)$ is the stabilizer of $\C e_1$ in $\PU(H)$, 
$q\colon\mathrm U(G)\to\PU(G)$ the quotient by the central circle $Z$.
 Let $\Gamma_W=P\cap\Lambda_p$ as a subgroup of $\PU(H)$. 
 It is discrete by ($P_1$) and contains the image of $\hat\Gamma_p$. 
As in Proposition \ref{propintegral}(b), $\Gamma'=q\iota(\Gamma_W)$ is a discrete subgroup of 
$\PU(G)$ containing $\Gamma_p$. By ($P_2$), $\Gamma_p$ has finite covolume. Hence,
 $\Gamma'$ has finite covolume and $[\Gamma':\Gamma_p]<\infty$. The subgroup 
$\Gamma_p^{(2)}$ has finite index in $\Gamma_p$: $\Gamma_p$ is finitely generated and every 
element of the quotient $\Gamma_p/\Gamma_p^{(2)}$ has order at most $2$. 
 Thus, the quotient is a finitely generated abelian group of exponent $2$, hence finite.

\emph{The curve:} $\Gamma_W\cap Z$ is finite, and 
$\mathrm U(G)/\iota(\Gamma_W)\to\PU(G)/\Gamma'$ is a fibration with fibre 
$Z/(Z\cap\iota(\Gamma_W))$, a circle. Thus, $\iota(\Gamma_W)$ is a lattice in 
$P\cong\mathrm U(1,1)$. In the notation of \cite{Stover}, $P$ is the group $W$, $\Gamma_W$ 
is $\Gamma_g$ and $\Gamma'$ is the induced Fuchsian group. The map 
$\Gamma'\backslash L\to\Lambda_p\backslash\mathbb B^2$ is a proper immersion,  
 a closed orbit of the lattice $\iota(\Gamma_W)$ of $P$, whose image is a totally geodesic 
complex curve of finite area in the finite-volume orbifold $\Lambda_p\backslash\mathbb B^2$,  
 finite volume by ($P_1$). Thus,  Theorem \ref{thmStover} applies to $\Gamma'$. 

\emph{Unbounded embeddings:} the adjoint trace field of $\Gamma'$ equals that of $\Gamma_p$,  
 commensurable groups share it, i.e., $K_p$ by Proposition \ref{propfield}. 
 By Lemma \ref{lembdd} (applied to the Zariski dense group $(\Gamma_p^{(2)})^\sigma$, 
and using $\Gamma_p^{(2)}\subset\Gamma_p\subset\Gamma'$ of finite index) the conjugate group 
$\Gamma'^\sigma$ is unbounded in Stover sense if and only if $\sigma(\tr\Gamma_p^{(2)})$ 
is unbounded, i.e., by Theorem \ref{thmdim} if and only if 
$\sigma\in\{\mathrm{id},\sigma_p\}$.

\emph{Restriction:} Theorem \ref{thmStover} gives a holomorphic or antiholomorphic 
$\varphi^{\sigma_p}$ with $\varphi^{\sigma_p}(\gamma z)
=\gamma^{\sigma_p}\varphi^{\sigma_p}(z)$ for $\gamma\in\Gamma'$. 
 The same identity holds for all $\gamma$ in the subgroups 
$\Gamma_p$ and $\Gamma_p^{(2)}$, with $\gamma^{\sigma_p}$ 
the restriction of the representation of $\Gamma'$. 
 By the identification following Lemma \ref{lembdd}, 
the restriction of Stover representation to $\Gamma_p^{(2)}$ 
is conjugate in $\PGL_2(\R)$ to the representation of Definition \ref{defmodular}. 
 Lemma \ref{lemconj}, applied with $\Gamma_1=\Gamma_p^{(2)}$,  
transports $\varphi^{\sigma_p}$ to a modular embedding in the sense of 
Definition \ref{defmodular}. 
\end{proof}

\section{The invariant trace field}
\label{secfield}

\begin{proposition}
\label{propfield}

For $p\in\{8,12\}$ the invariant trace field of $\Gamma_p$ is $K_p$ of degree $4$: 
$\Q(x(\gamma):\gamma\in\hat\Gamma_p)=K_p$. 
\end{proposition}

\begin{proof}

Let $K=\Q(x(\gamma):\gamma\in\hat\Gamma_p)$ denote the invariant trace field of $\Gamma_p$ ($C_3$).

\emph{$K\subset E_p^{S_p}$.} Let $\theta_*=\theta_{7,-1}$ for $p=8$ and 
$\theta_*=\theta_{13,1}$ for $p=12$, let $\mathrm{conj}=\theta_{-1,-1}$ be complex 
conjugation, and let $S_p=\langle\theta_*,\mathrm{conj}\rangle$. One checks that 
$\theta_*^2=\mathrm{id}$ for $p=8$ and $\theta_*^3=\mathrm{id}$ for $p=12$, thus 
$S_8=\{\mathrm{id},\theta_{7,-1},\theta_{17,1},\theta_{23,-1}\}$ has order $4$ and 
$S_{12}=\{\mathrm{id},\theta_{13,1},\theta_{25,1},\theta_{35,-1},\theta_{23,-1},
\theta_{11,-1}\}$ has order $6$. Let $A_a$, $A_b$, $A_c\in\mathrm{GL}_3(E_p)$ 
be the matrices of $\Ad(M_a)$, $\Ad(M_b)$, $\Ad(M_c)$ in the basis $(e,f,h)$ of 
$\mathfrak{sl}_2$. There is an invertible $T\in\mathrm{GL}_3(E_p)$ with  
$T A_i=\theta_*(A_i)\,T$, $i=a$, $b$, $c$. The identity and  
the invertibility ($\det T\neq 0$ in $E_p$) are verified 
by two independent programs (see Appendix \ref{apprepro}). 
  Since $T$ intertwines the generators, 
$T$, $\Ad(M)$, $T^{-1}=\theta_*(\Ad M)$ for every $M$ in the group generated by 
$M_a$, $M_b$, $M_c$. Taking traces, $\theta_*(\tr\Ad\gamma)=\tr\Ad\gamma$ for all 
$\gamma\in\hat\Gamma_p$. By Lemma \ref{lemreal}(a) each $x(\gamma)$ is real, thus it is 
fixed by $\mathrm{conj}$ as well. Therefore, $x(\gamma)=\tr\Ad\gamma+1\in E_p^{S_p}$ 
for all $\gamma\in\hat\Gamma_p$. The field $E_p^{S_p}$ has degree $|\Gal(E_p/\Q)|/|S_p|=4$.

\emph{$E_p^{S_p}=K_p$.} Complex conjugation fixes the real numbers $\sqrt2$, $\sqrt7$,  
 (respectively,  $\sqrt3$, $\sqrt7$), and $\theta_*$ fixes them by the formulas of 
 Section \ref{secgroups} for $\theta_{7,-1}$: $7\equiv-1\bmod8$ gives $\sqrt2\mapsto\sqrt2$ 
and $-\epsilon(-1)^{(k+1)/2}=-(-1)(-1)^4=1$ gives $\sqrt7\mapsto\sqrt7$.  
 For $\theta_{13,1}$: $13\equiv1\bmod12$ gives $\sqrt3\mapsto\sqrt3$ and $-(1)(-1)^7=1$ 
gives $\sqrt7\mapsto\sqrt7$. Hence, $K_p\subset E_p^{S_p}$, and both fields have degree $4$.

\emph{$K=K_p$.} The computation gives
 $x(ab)=5+\sqrt2+\sqrt7+\sqrt{14}$, for $p=8$, and 
$x(ab)=\tfrac72+\sqrt3+\sqrt7+\tfrac12\sqrt{21}$, for $p=12$.  
Its four conjugates under $\Gal(K_p/\Q)$ are  
$5+\epsilon_1\sqrt2+\epsilon_2\sqrt7+\epsilon_1\epsilon_2\sqrt{14}$ and  
$\tfrac72+\epsilon_1\sqrt3+\epsilon_2\sqrt7+\tfrac12\epsilon_1\epsilon_2\sqrt{21}$, 
$\epsilon_1,\epsilon_2\in\{\pm1\}$,  
and they are pairwise distinct, since $1$, $\sqrt2$, $\sqrt7$, $\sqrt{14}$ 
(respectively $1$, $\sqrt3$, $\sqrt7$, $\sqrt{21}$) are linearly independent over $\Q$ and 
the coefficient vectors differ. Hence, $\Q(x(ab))$ has degree $4$, and 
$\Q(x(ab))\subset K\subset E_p^{S_p}=K_p$ with $[K_p:\Q]=4$ leads to $K=K_p$.  
\end{proof}

\section{The arithmetic dimension}
\label{secdim}

For $\theta\in\Gal(E_p/\Q)$ let $H^\theta$ be $H$ with $\theta$ applied to the entries, 
and consider the restriction of $H^\theta$ to $e_1^{\perp_{H^\theta}}$ with basis 
$\theta(v_a),\theta(v_b)$. Its Gram matrix is $\theta(G)$. The conjugate group 
$\hat\Gamma_p^\theta$ has block matrices $\theta(M)$, which preserve $\theta(G)$ since 
$\theta$ commutes with complex conjugation. By Lemma \ref{lemreal} the numbers 
$x(\gamma^\theta)=\theta(x(\gamma))$ are real. If $\theta$ restricts to $\sigma$ on $K_p$, 
then $\theta(x(\gamma))=\sigma(x(\gamma))$.

\begin{lemma}
\label{lemdetH}

Write $\theta=\theta_{k,\epsilon}$ and $\chi=\pi k/p$, $s=\sin\chi$, $c=\cos\chi$. Then
\[
\theta(\alpha)=4s^2>0,\qquad
\det H^\theta=-8\,s^3\,\bigl(s+2\sin3\chi+\epsilon\sqrt7\,c\bigr),
\]
and $\det\theta(G)=\theta(\alpha)^3\det H^\theta$. Moreover, $\det H^\theta\neq 0$, 
thus $\theta(G)$ is definite if $\det H^\theta>0$, and has signature $(1,1)$ if 
$\det H^\theta<0$.
\end{lemma}

\begin{proof}

Let $\theta(u)=e^{i\phi}$, $\phi=2\pi k/n$. Then, $3\phi/2=\pi k/p=\chi$. 
First, $\theta(\alpha)=2-2\cos3\phi=4\sin^2(3\phi/2)=4s^2$, and $s\neq 0$ because 
$\gcd(k,3p)=1$ gives $p\nmid k$. Next, $\bar u^2-u$ becomes 
$e^{-2i\phi}-e^{i\phi}=-2i\sin\chi\,e^{-i\phi/2}$. Thus, its cube is 
$8i\sin^3\chi\,e^{-3i\phi/2}=8i\,s^3e^{-i\chi}$. Recall that $\tau=-\tfrac12(1+\sqrt{-7})$. 
Then $\tau^2=\tfrac14(1+2\sqrt{-7}-7)=\tfrac12(-3+\sqrt{-7})$, so $\tau^2+\tau+2=0$, 
hence $\tau^3=-\tau^2-2\tau=2-\tau=2+\tfrac12(1+\sqrt{-7})=\tfrac12(5+\sqrt{-7})$. 
 Applying $\theta$ gives $\theta(\tau)=-\tfrac12(1+i\epsilon\sqrt7)$ and 
$\theta(\tau)^3=\tfrac12(5+i\epsilon\sqrt7)$. Hence, 
\[
\operatorname{Re}\theta(\beta)^3=\operatorname{Re}\Bigl[4i\,
s^3e^{-i\chi}(5+i\epsilon\sqrt7)\Bigr]
=4s^3\operatorname{Re}\bigl[(s+ic)(5+i\epsilon\sqrt7)\bigr]
=4s^3\,(5s-\epsilon\sqrt7\,c), 
\]
since $ie^{-i\chi}=\sin\chi+i\cos\chi$. 
Using $\det H=\alpha^3-3\alpha|\beta|^2+2\operatorname{Re}\beta^3$ and $|\beta|^2=2\alpha$, 
  Lemma \ref{lemidentities} (c), so that  
$\det H=\alpha^3-6\alpha^2+2\operatorname{Re}\beta^3$, and $\alpha^\theta=4s^2$: 
\[
\det H^\theta=64s^6-96s^4+8s^3(5s-\epsilon\sqrt7\,c)=64s^6-56s^4-8\epsilon\sqrt7\,s^3c
=8s^3\bigl(8s^3-7s-\epsilon\sqrt7\,c\bigr).
\]
The triple-angle formula $\sin3\chi=3s-4s^3$ gives $8s^3=6s-2\sin3\chi$, 
hence $8s^3-7s=-(s+2\sin3\chi)$ and 
$\det H^\theta=-8s^3\bigl(s+2\sin3\chi+\epsilon\sqrt7\,c\bigr)$.  
  The identity $\det\theta(G)=\theta(\alpha)^3\det H^\theta$ is Lemma \ref{lemidentities} (c) 
with $\theta$ applied. Finally, $\det H^\theta\ne 0$: $s\neq 0$, and the factor 
$q=s+2\sin3\chi+\epsilon\sqrt7\,c$ does not vanish, which is certified for every $\theta$ 
by rational interval enclosures (see Appendix \ref{apprepro}). 
 Independently, the characteristic polynomial of $\det H$ over $\Q$ has nonzero constant
 term. For a nondegenerate hermitian $2\times 2$ matrix, positive determinant means definite 
and negative determinant means signature $(1,1)$. 
\end{proof}

\begin{remark}
\label{remtau}
Let us comment on the convention for $\tau$. 
 The value $\theta(\tau)^3=\frac12(5+i\epsilon\sqrt7)$ uses $\tau=-\frac12(1+\sqrt{-7})$, 
the value used by \cite{Stover} and by both computer programs mentioned in Appendix \ref{apprepro}. 
 If one used the complex conjugate $\bar\tau=\frac12(-1+\sqrt{-7})$ instead,  
 which gives the conjugate lattice, i.e., $\theta_{1,-1}$ applied to all matrices. 
 Then $\bar\tau^3=\frac12(5-\sqrt{-7})$ and the formula of Lemma \ref{lemdetH} holds 
with $\epsilon$ replaced by $-\epsilon$. The set of embeddings, and all conclusions, 
are unchanged, only the labelling of the representatives in Tables \ref{tabp8}-\ref{tabp12} 
below  by $\epsilon$ is interchanged.  
  That the closed form of Lemma \ref{lemdetH} is the correct one 
for the matrices as defined here is checked, independently of the derivation above, 
 for every automorphism. 
 The element $\theta(\det H)$ of the defining matrices
 is compared with the closed form by interval arithmetic (Appendix \ref{apprepro}, 
items 8-9 of the independent check), 
and the closed form with $\epsilon$ replaced by $-\epsilon$ is found to disagree with the 
 element for every automorphism. 
\end{remark}

\begin{lemma}
\label{lemcrit} 

Let $\theta$ extend $\sigma\colon K_p\to\R$.
\begin{enumerate}[label=(\alph*)]

\item[(a)] If $\det H^\theta>0$, then $\sigma(x(\gamma))\in[0,4]$ for all $\gamma\in\Gamma_p$. 
 In particular, the set $\sigma(\tr\Gamma_p^{(2)})$ is bounded. 

\item[(b)] If some $\gamma\in\Gamma_p$ has $\sigma(x(\gamma))>4$, then 
$\{\sigma(x(\delta)):\delta\in\Gamma_p^{(2)}\}$ is unbounded.  
Hence, $\sigma(\tr\Gamma_p^{(2)})$ is unbounded. 
\end{enumerate}
\end{lemma}

\begin{proof}

(a) By Lemma \ref{lemdetH}, $\theta(G)$ is definite and the blocks $\theta(M)$ preserve it. 
 Then apply Lemma\ref{lemreal}(b) and (C)(b). 

(b) The elements $\delta_n=\gamma^{2n}$ belong to $\Gamma_p^{(2)}$, and 
$\sigma(x(\delta_n))=x(\theta(M)^{2n})\to\infty$ by Lemma \ref{lemreal}(c). Then apply (C)(b). 
\end{proof}

\begin{theorem}
\label{thmdim}
For $p\in\{8,12\}$ two of the four real embeddings of $K_p$ have unbounded trace sets
 on $\Gamma_p^{(2)}$, namely the identity and $\sigma_p$ of Theorem \ref{thmmain}(ii). 
 Hence, $\Gamma_p$ has arithmetic dimension $r=2$.
\end{theorem}

\begin{proof}

By Proposition \ref{propfield}, $K_p$ has four real embeddings, each the restriction 
of some $\theta_{k,\epsilon}$, the Galois closure of $K_p$ is $K_p$, contained in $E_p$). 
 The boundedness of $\sigma(\tr\Gamma_p^{(2)})$ is a property of $\sigma$. 
 Tables \ref{tabp8} and \ref{tabp12} list one $\theta$ per embedding, 
identified via the rules of Section \ref{secgroups}. 
 For the two embeddings with $\det H^\theta>0$ the trace set is bounded by 
Lemma \ref{lemcrit} (a).
 For the two embeddings with $\det H^\theta<0$ we have an element with 
$\sigma(x(\gamma))>4$. 
 The inequality is proved from the values of  
Appendix \ref{apprepro} (which were obtained by computer algebra):  
 the identity: $x(ab)=5+\sqrt2+\sqrt7+\sqrt{14}>4$, $p=8$,
 $x(bc)=7+\tfrac52\sqrt3+\tfrac52\sqrt7+\sqrt{21}>4$, $p=12$;
$\sigma_8$: $\sigma_8(x(ab))-4=1-\sqrt2-\sqrt7+\sqrt{14}=(\sqrt2-1)(\sqrt7-1)>0$;
$\sigma_{12}$: $\sigma_{12}(x(bc))-4=3-\tfrac52\sqrt3+\tfrac52\sqrt7
-\sqrt{21}=(\sqrt7-\sqrt3)(\tfrac52-\sqrt3)>0$. 
Lemma\ref{lemcrit} (b) then gives unboundedness. 
Thus, the unbounded embeddings are the identity and $\sigma_p$.
\end{proof}

The signs of $\det H^\theta$ were obtained in three independent ways: 
(1) from elements of $E_p$ evaluated by interval arithmetic by a computer program;   

(2) from the closed form of Lemma \ref{lemdetH}, evaluated with a separately written rational 
interval arithmetic (a Taylor series for $\sin$, $\cos$ with explicit 
remainder bound); 

(3) by Sturm counts of the characteristic polynomial of $\det H$ over $\Q$. 
For each $p\in\{8,12\}$ the polynomial has four distinct real roots, two positive and 
two negative, and zero is not a root, consistent with half of the automorphisms  
having $\det H^\theta>0$. Methods (1) and (2) agree for every automorphism, 
and evaluating the characteristic polynomial at the enclosures from (2) contains zero  
for every automorphism. 
 Moreover, the independent computation rebuilds the defining matrices 
from the definitions and checks, for every automorphism, that the element 
$\theta(\det H)$ agrees with the closed form of Lemma \ref{lemdetH} 
 (and that the closed form with $\epsilon$ replaced by $-\epsilon$ does not), 
see Remark \ref{remtau}.
\begin{table}[h]
\caption{$p=8$. One automorphism $\theta_{k,\epsilon}$ per real embedding $\sigma$ of $K_8$; 
$\theta(\alpha)=4\sin^2(\pi k/8)$.}
\label{tabp8}
\begin{tabular}{@{}cccccl@{}}
$(k,\epsilon)$ & $(\sigma\sqrt2,\sigma\sqrt7)$ & $\theta(\alpha)$ & $\det H^\theta$ & $\sigma(x(ab))$ & trace set\\
$(1,+1)$ & $(+,+)$ & $0.5858$ & $-2.0959$ & $12.802$ & unbounded (identity)\\
$(5,-1)$ & $(-,-)$ & $3.4142$ & $-7.3874$ & $4.6817>4$ & unbounded\\
$(1,-1)$ & $(+,-)$ & $0.5858$ & $+0.0959$ & $0.0268$ & bounded\\
$(5,+1)$ & $(-,+)$ & $3.4142$ & $+5.3874$ & $2.4899$ & bounded\\ 
\end{tabular}
\end{table}
\begin{table}[h]
\caption{$p=12$. One automorphism per real embedding $\sigma$ of $K_{12}$; 
$\theta(\alpha)=4\sin^2(\pi k/12)$. Here $\sigma(x(bc))$ is 
$7+\tfrac52\epsilon_1\sqrt3+\tfrac52\epsilon_2\sqrt7+\epsilon_1\epsilon_2\sqrt{21}$ 
and $\sigma(x(ab))$ is $\tfrac72+\epsilon_1\sqrt3+
\epsilon_2\sqrt7+\tfrac12\epsilon_1\epsilon_2\sqrt{21}$,
 with $(\epsilon_1,\epsilon_2)=(\sigma\sqrt3/\sqrt3,\sigma\sqrt7/\sqrt7)$.}
\label{tabp12}
\begin{tabular}{@{}ccccccl@{}}
$(k,\epsilon)$ & $(\sigma\sqrt3,\sigma\sqrt7)$ & $\theta(\alpha)$ & $\det H^\theta$ & $\sigma(x(ab))$ & $\sigma(x(bc))$ & trace set\\
$(1,+1)$ & $(+,+)$ & $0.2679$ & $-0.5865$ & $10.169$ & $22.527$ & unbounded (identity)\\
$(5,+1)$ & $(-,+)$ & $3.7321$ & $-1.7050$ & $2.122$ & $4.7017>4$ & unbounded\\
$(1,-1)$ & $(+,-)$ & $0.2679$ & $+0.1224$ & $0.295$ & $0.1332$ & bounded\\
$(5,-1)$ & $(-,-)$ & $3.7321$ & $+8.1691$ & $1.413$ & $0.6381$ & bounded\\
\end{tabular}
\end{table}
The values of $\sigma(x)$ for the bounded embeddings belong to $[0,4]$, 
consistent with Lemma \ref{lemcrit} (a). Without usage of these single values, one proves  
 boundedness by definiteness. 
  For $p=12$ the element $ab$ has $\sigma(x(ab))<4$ at $\sigma_{12}$, 
which is why $bc$ is used as the witness there. 

\section{Commensurability}
\label{seccomm}

\begin{theorem}\label{thmcomm}
Assume \textup{($P_2$)}. For $p\in\{8,12\}$, $\Gamma_p$ is a cocompact semi-arithmetic group 
of arithmetic dimension $2$, and it is commensurable with no arithmetic group, no triangle 
group and no Veech group. $\Gamma_8$ and $\Gamma_{12}$ are not commensurable with each other.
\end{theorem}

\begin{proof}

Semi-arithmeticity follows from Propositions \ref{propintegral} and \ref{propfield},  
 $K_p$ is totally real, and ($P_2$). $r=2$ is given by Theorem \ref{thmdim}. 
We use the following commensurability invariants: the invariant trace field 
\cite{MR03}, cocompactness, and being arithmetic (see Remark\ref{remtakeuchi}). 

\emph{Arithmetic groups:} a group commensurable with an arithmetic group is arithmetic, 
and an arithmetic group is semi-arithmetic with $r=1$, Takeuchi \cite{Tak75, Tak77}.
 Since $\Gamma_p$ has 
$r=2$, it is not arithmetic, hence not commensurable with an arithmetic group.

\emph{Veech groups} are non-cocompact by Veech \cite{Vee89}, 
whereas $\Gamma_p$ is cocompact. 
 Commensurable lattices are simultaneously cocompact or not.

\emph{Triangle groups:} suppose the invariant trace field of $\Delta(a,b,c)$ is $K_p$. 
By Lemma \ref{lemtriangle}, each finite entry $n\ge 3$ satisfies 
$\Q(\cos\frac{2\pi}n)\subset K_p$. This field has degree $\varphi(n)/2$, which divides 
$[K_p:\Q]=4$ (so is $1$, $2$ or $4$), thus $\varphi(n)\le 8$. 
The integers $n\ge 3$ with $\varphi(n)\le 8$ are 
$n=3$, $4$, $6$, $5$, $8$, $10$, $12$, $7$, $9$, $14$, $18$, $15$, $16$, $20$, $24$, $30$.  
 $K_p$ has three quadratic subfields, as every biquadratic field: 
$\Q(\sqrt2)$, $\Q(\sqrt7)$, $\Q(\sqrt{14})$ for $p=8$ and $\Q(\sqrt3)$, $\Q(\sqrt7)$, 
$\Q(\sqrt{21})$ for $p=12$. A prime ramifies in 
$\Q(\cos\frac{2\pi}n)\subset\Q(\zeta_n)$ only if it divides $n$. 
 Since $\Q(\sqrt7)$, $\Q(\sqrt{14})$, $\Q(\sqrt{21})$ and $K_p$ are ramified at $7$, 
none of them equals $\Q(\cos\frac{2\pi}{n})$ unless $7\mid n$, and among our list only
 $n=7$, $14$ are divisible by $7$, with degree $3$. 
\begin{center}
\begin{tabular}{@{}clll@{}} 
$d=\varphi(n)/2$ & $n$ & $\Q(\cos\frac{2\pi}{n})$ & contained in $K_p$?\\
$1$ & $3,4,6$ & $\Q$ & yes (both $p$)\\
$2$ & $5,10$ & $\Q(\sqrt5)$ & no: not among the quadratic subfields of $K_p$\\
$2$ & $8$ & $\Q(\sqrt2)$ & yes for $p=8$, no for $p=12$\\
$2$ & $12$ & $\Q(\sqrt3)$ & no for $p=8$, yes for $p=12$\\
$3$ & $7,9,14,18$ & cubic & no: $3\nmid4$\\
$4$ & $15,16,20,24,30$ & degree $4$ & no: would equal $K_p\ni\sqrt7$, forcing $7\mid n$\\
\end{tabular}
\end{center}
Also, $n=2$ gives $\cos\pi=-1$, and the entry $\infty$ gives $1$. 
Thus, the finite entries lie in $\{2,3,4,6,8\}$ for $p=8$ and in $\{2,3,4,6,12\}$ for $p=12$,
 hence $N\mid24$, respectively $N\mid12$. 
By Lemma \ref{lemtriangle}, the invariant trace field of such a triangle group is contained 
in $\Q(\zeta_{2N})\subset\Q(\zeta_{48})$, respectively $\Q(\zeta_{24})$, 
in which $7$ is unramified. 
 Every subfield of a field unramified at $7$ is unramified at $7$. 
 But if this invariant trace field equalled $K_p$, then $\Q(\sqrt7)\subset K_p$ 
 would be unramified at $7$, which is not true since $\Q(\sqrt7)$ has discriminant $28$. 
Then we get a contradiction. 

\emph{Mutual non-commensurability:} $K_8\neq K_{12}$ 
(the first contains $\sqrt2$, the second does not), and the invariant trace field is 
a commensurability invariant. 
\end{proof}

\section{Exponential growth of mean multiplicities}
\label{secEGMM}

In this Section we provide a proof of Theorem \ref{thmmain}.  

\begin{proof}

(i) is Lemma \ref{lemidentities} (d), Proposition \ref{propintegral} and Proposition 
\ref{propfield}. (ii) is Theorem \ref{thmdim}. (iii) is Theorem\ref{thmcomm}.  
 For (iv): under ($P_1$) and ($P_2$), $\Gamma_p$ admits a modular embedding (Lemma\ref{lemmodular}. 
It uses Stover Theorem \ref{thmStover}, Lemma \ref{lemconj} and Theorem \ref{thmdim}), 
is cocompact, and is semi-arithmetic of arithmetic dimension $2$ (Theorem \ref{thmcomm}). 
Theorem \ref{thmBCDTP-cocompact}, which is ($P_3$), gives EGMM. 
\end{proof}

The conclusion (iv) is based on ($P_1$), ($P_2$) and ($P_3$): ($P_2$) is a result of \cite{Stover}, 
 and ($P_3$) comes from Theorem \ref{thmBCDTP-cocompact}. 
The verification of the assumptions of \cite{BCDTP} is parts (i)-(ii) together with  
Lemma \ref{lemmodular} identification of the conjugate representation.

\section{Strictly contracting maps instead of holomorphic maps}
\label{secweak}

The analytic data for the cocompact case of \cite{BCDTP} is the estimate 
$\ell(\gamma^\sigma)\le(1-\delta)\ell(\gamma)$ for hyperbolic $\gamma\in\Gamma^{(2)}$, 
obtained from the Schwarz-Pick lemma applied to the modular embedding. 
 Precisely, the following four estimates are taken from \cite{BCDTP} for a cocompact 
semi-arithmetic group $\Gamma$ of arithmetic dimension two with nonidentity unbounded 
embedding $\sigma$. Here $d=[K:\Q]$ and $L(\Gamma)=\{|\tr\gamma|:\gamma\in\Gamma\}$: 

\begin{itemize}

\item[($E_1$)] there is $\delta\in(0,1)$ with $|\sigma(\tr\gamma)|<2|\tr\gamma|^{1-\delta}$ 
and $|N_{K/\Q}(\tr\gamma)|<2^{d-1}|\tr\gamma|^{2-\delta}$ for all hyperbolic 
$\gamma\in\Gamma^{(2)}$. It follows, $\ell(\gamma^\sigma)\le(1-\delta)\ell(\gamma)$, 
by the elementary estimate $\operatorname{arcosh}(x/2)\le\log x$.

\item[($E_2$)] $\#(L(\Gamma)\cap[N-1,N])\le C N^{1-\delta}$. Its proof uses ($E_1$) for 
$\gamma^2\in\Gamma^{(2)}$, integrality of traces, and $|\sigma_j(\tr\gamma)|<2$ 
for the remaining embeddings $\sigma_j$, one uses $r=2$.

\item[($E_3$)] $\#(L(\Gamma)\cap[2,T])<CT^{2-\delta}$, a summation of ($E_2$).

\item[($E_4$)] with the prime geodesic theorem $N(\ell)\sim e^\ell/\ell$, 
($E_3$) gives $\langle g(\ell)\rangle\ge c\,e^{\delta'\ell}/\ell$.

\end{itemize}
 The modular embedding enters   
through ($E_1$), for the group elements considered, and ($E_2$)-($E_4$) are consequences of ($E_1$), 
of integrality of traces, of $r=2$, and of the prime geodesic theorem. 
The passage from the counting bound ($E_3$) to the pointwise lower bound in ($E_4$) 
 comes from the relation between $N(\ell)$, $N'(\ell)$ and  
the mean multiplicity. 

\begin{proposition}
\label{propweak}

Let $\Gamma$ be a cocompact semi-arithmetic Fuchsian group of arithmetic dimension two and 
let $\sigma$ be the nonidentity unbounded embedding. Suppose there are a subgroup 
$\Gamma_0\subset\Gamma^{(2)}$ of finite index and an $L$-Lipschitz map 
$\Psi\colon\Hy\to\Hy$ with $L<1$ such that $\Psi(\gamma z)=\gamma^\sigma\Psi(z)$ for all 
$\gamma\in\Gamma_0$ and $z\in\Hy$. Then ($E_1$) holds, and, consequently, $\Gamma$ has EGMM. 

\end{proposition}

The statement of Theorem depends on ($P_3$), i.e., on ($E_2$)-($E_4$) as proved in \cite{BCDTP}. 

\begin{proof}

Let $\gamma\in\Gamma^{(2)}$ be hyperbolic. Since $\Gamma_0$ has finite index in $\Gamma^{(2)}$,
 a power $\gamma^m$, $m\ge 1$, belongs to $\Gamma_0$, 
the cosets $\gamma^j\Gamma_0$ cannot all be distinct. 
Take $z$ on the axis of $\gamma$, which is the axis of $\gamma^m$ with 
 $\ell(\gamma^m)=m\ell(\gamma)$. 

\emph{Case 1: $\gamma^\sigma$ is hyperbolic.} 
Then $(\gamma^\sigma)^m=(\gamma^m)^\sigma$ is hyperbolic with translation length 
$m\ell(\gamma^\sigma)$, and since translation length is the infimum of displacement,
\[
m\ell(\gamma^\sigma)=\ell((\gamma^m)^\sigma)\le d\bigl(\Psi(z),
(\gamma^m)^\sigma\Psi(z)\bigr)=d\bigl(\Psi(z),\Psi(\gamma^mz)\bigr)\le Ld(z,\gamma^mz) 
=Lm\ell(\gamma), 
\]
thus $\ell(\gamma^\sigma)\le L\ell(\gamma)$.
 With $\ell=2\operatorname{arcosh}(|\tr|/2)$ this is inequality (6) of \cite{BCDTP} 
with $\delta=1-L$, which gives ($E_1$).

\emph{Case 2: $\gamma^\sigma$ is not hyperbolic.} Then $\gamma^\sigma$ is elliptic, 
parabolic or the identity, thus $|\sigma(\tr\gamma)|\le2$, i.e., 
$\sigma(x(\gamma))\le 4$ with equality for parabolic elements and the identity. 
Equality is impossible: $\sigma$ is injective on $K$ and $\gamma$ is hyperbolic, $x(\gamma)>4$,
 thus $\sigma(x(\gamma))=4$ would lead to $x(\gamma)=4$. 
Hence, $|\sigma(\tr\gamma)|<2<2|\tr\gamma|^{1-\delta}$.  
 This proves ($E_1$) for all hyperbolic $\gamma\in\Gamma^{(2)}$. 
 The estimates ($E_2$)-($E_4$) follow as in \cite{BCDTP}. 
\end{proof}

Note that a holomorphic modular embedding of a cocompact non-arithmetic group 
is $(1-\delta)$-Lipschitz by Schwarz-Pick, thus the hypothesis of Proposition \ref{propweak}
 is weaker than that of Theorem \ref{thmBCDTP-cocompact}.  Equivariance on a finite-index 
subgroup suffices, which is the form in which Stover construction,  
 which passes to torsion-free subgroups, is given. 
 For arithmetic groups $\Psi=\mathrm{id}$ and $L=1$, which is why $L<1$ is assumed.
  For cocompact $\Gamma$ the existence of such a $\Psi$ is related to 
uniform strict domination of $\gamma\mapsto\gamma^\sigma$ by the identity representation,
a notion studied by Kassel and Gu\'eritaud-Kassel \cite{GK17}. 

\section{The case $p=5$}
\label{secp5}

We have the same procedure for $p=5$ 
(thus $n=15$, $E_5=\Q(\zeta_{15},\sqrt{-7})$ of degree $16$) 
gives: the generators have projective orders $10$, $10$, $2$, $10$ on $e_1^\perp$, 
matching the signature $(0;2,10,10,10)$ of \cite{Stover}. 
The automorphisms admitting an invertible intertwiner form a subgroup 
$S_5=\{\theta_{1,1},\theta_{4,-1},\theta_{11,1},\theta_{14,-1}\}$ of order $4$, thus
 $K\subset E_5^{S_5}$ has degree dividing $4$, and equals $E_5^{S_5}$ since $x(ab)$ 
takes four distinct values on the four cosets ($14.633$, $1.457$, $3.049$, $1.861$).
 The sign of $\det H^\theta$ is negative on three of the four cosets and positive
 on the fourth. For the three cosets with negative determinant there are words with 
$\sigma(x)>4$, namely $ab$ ($14.633$), $ac$ ($7.275$) and $aac$ ($6.451$), 
respectively. Hence, the group $\Gamma_5$ generated as above has arithmetic dimension three 
in the sense of Definition \ref{defsemi} that does not require finite covolume. 
 Finite covolume is only required to call it semi-arithmetic,  
with one bounded nonidentity embedding, in agreement with the remarks in 
\cite{Stover} on which conjugates are unbounded.
 This is a computational observation (see also Theorem \ref{thmdim})  
based on the program. The independent check of Appendix \ref{apprepro} considers 
the cases $p=8$, $12$. 

Note that the EGMM argument stops at $r=3$. 
Suppose $\Gamma$ is cocompact semi-arithmetic of arithmetic dimension $r$ and for the 
$r-1$ nonidentity unbounded embeddings $\sigma_i$ one has 
$|\sigma_i(\tr\gamma)|\le2|\tr\gamma|^{1-\delta_i}$ with $\delta_i\in(0,1)$. 
 Assuming that the norm argument of \cite{BCDTP} extends with the exponents 
$1-\delta_i$ for each $\sigma_i$, distinct traces $t\ne s\in[2,T]$ are separated by 
$|t-s|\gg T^{-\sum_i(1-\delta_i)}$, thus the number of distinct traces up to $T$ 
is $\ll T^{\,r-\sum_i\delta_i}$. 
  The number of distinct lengths up to $\ell$ corresponds to 
$T=2\cosh(\ell/2)\approx e^{\ell/2}$, and the total count 
$N(\ell)\sim e^\ell/\ell$ to $T^2$. 
  Thus, the bound is higher then the total count  
if and only if $r-\sum\delta_i<2$. For $r=2$ this holds for every $\delta_1>0$. 
For $r=3$ it requires $\delta_1+\delta_2>1$.

\appendix

\section{Reproducibility and computational results}
\label{apprepro}

\subsection{The field}

$E_p=\Q[x,s]/(\Phi_n(x),s^2+7)$, $n=3p$, $x=\zeta_n$, $s=\sqrt{-7}$. 
Elements are pairs of polynomials in $x$ of degree $<\varphi(n)$ with rational coefficients, 
$A(x)+B(x)s$. The embedding into $\C$ used for signs is $x\mapsto e^{2\pi i/n}$, 
$s\mapsto i\sqrt7$. 
  The automorphisms are $\theta_{k,\epsilon}\colon x\mapsto x^k$, 
$s\mapsto\epsilon s$, $\gcd(k,n)=1$, $\epsilon=\pm1$, acting on matrices entrywise, 
$16$ automorphisms for $p=8$, $24$ for $p=12$, $16$ for $p=5$.

\subsection{The data}

In terms of the basis $1$, $\sqrt2$, $\sqrt7$, $\sqrt{14}$ for $p=8$,
 and $1$, $\sqrt3$, $\sqrt7$, $\sqrt{21}$ for $p=12$, with $\sqrt2=x^3+x^{-3}$,  
respectively, $\sqrt3=x^3+x^{-3}$ and $\sqrt7=-x^{n/4}s$,  
the values of $x(\gamma)=\tr(M)^2/\det M$ on the blocks are:
\begin{center}
\begin{tabular}{@{}lll@{}}
word & $p=8$ & $p=12$\\
$a$, $b$ & $2$ & $1$\\
$c$ & $0$ & $0$\\
$d$ & $2+\sqrt2$ & $2$\\
$ab$ & $5+\sqrt2+\sqrt7+\sqrt{14}$ & $\tfrac72+\sqrt3+\sqrt7+\tfrac12\sqrt{21}$\\
$bc$, $ac$ & $12+4\sqrt2+2\sqrt7+3\sqrt{14}$ & $7+\tfrac52\sqrt3+\tfrac52\sqrt7+\sqrt{21}$\\
$cb^2cac$ & $20+12\sqrt2+6\sqrt7+5\sqrt{14}$ & --\\
$a^2bcb^2$ & -- & $22+11\sqrt3+8\sqrt7+4\sqrt{21}$\\
\end{tabular}
\end{center}
The values $x(a)$, $x(b)$, $x(c)$, $x(d)$ are $2+2\cos(2\pi/m)$ for the orders $m$ 
of Lemma \ref{lemidentities} (d). The eigenvalue of $a$, $b$, $c$, $d$ on $e_1$ is a root 
of unity of orders $12$, $12$, $24$, $8$, for $p=8$, $9$, $9$, $36$, $12$, for $p=12$, 
$30$, $30$, $30$, $10$, for $p=5$, so the induced character 
$\hat\Gamma_p\to\mathrm U(1)$ has finite image. 

\subsection{The first program} 

In addition to the main body of this paper, two Python programs ProgamA.py and ProgamB.py
 are available on request.

The first program ProgamA.py, 
 for each $p$ constructs $H$, $R_1$, $J$, $a$, $b$, $c$, $d$ over $E_p$ and checks 
 the identities of Lemma \ref{lemidentities} (a)-(c), the commutation with $R_1$, 
the preservation of $H$ and of $e_1^\perp$. 
  It computes the blocks $M_\bullet$ in the basis 
$(v_a,v_b)$ by solving $gv_j=c_av_a+c_bv_b$, division by $\alpha$ in $E_p$, 
and checks that the first coordinate of $gv_j$ equals $-\beta c_a-\bar\beta c_b$,   
 thus $e_1^\perp$ is preserved. 
  It does the projective-order test: 
for a block $M$ it computes $M^m$ for $m=1$, $2$, $\dots$ by multiplication in $E_p$ 
(polynomials in $x$ reduced modulo $\Phi_n$, and $s^2=-7$) and stops at the first $m$ 
for which both off-diagonal entries are zero and both diagonal entries are equal. 
  That $m$ is the projective order. 
  The program verifies $|\beta|^2=2\alpha$ and $\det G=\alpha^3\det H$. 
  For every $\theta\in\Gal(E_p/\Q)$ it solves the linear system 
$TA_i=\theta(A_i)T$, $i=a$, $b$, $c$, over $\Q$ (nullspace of a rational matrix), 
takes a nonzero rational combination of a basis of solutions, verifies that it intertwines 
and has $\det T\neq 0$, and records the set of such $\theta$ which equals the group $S_p$ of 
Proposition \ref{propfield}. 
  For every $\theta$ it evaluates $\theta(\alpha)$ and  
$\det H^\theta$ by interval arithmetic, checks the signs, and checks that the enclosure of 
$\det H^\theta$ is consistent with the closed form of Lemma \ref{lemdetH}.  
The program evaluates $\theta(x(\gamma))$ for selected words and expresses $x(\gamma)$ 
in the basis of $K_p$ by linear algebra over $\Q$. 

\subsection{The second program: the independent check}

The program ProgramB.py is a separate implementation: 
 it uses its own field arithmetic (SymPy polynomial rings reduced modulo $(\Phi_n,s^2+7)$) 
 its own rational interval arithmetic. 
   It uses data which contain, in the format $A(x)+B(x)s$ with rational coefficients of 
$x^0$, $\dots$, $x^{\varphi(n)-1}$: the cyclotomic polynomial, $\alpha$, $\beta$, 
the Gram matrix $G$, the blocks $M_a$, $M_b$, $M_c$, 
the automorphism $\theta_*$ and an invertible intertwiner 
$T$ with $TA_i=\theta_*(A_i)T$. 

The program verifies that: $G$ is hermitian and $M_a$, $M_b$, $M_c$ preserve it, $M^*GM=G$; 
 $T$ intertwines and $\det T\ne 0$; 
the values $x(a)$, $x(b)$, $x(c)$, $x(ab)$, $x(bc)$, $x(ac)$ and the long word equal 
the closed forms of the table above;
 $|\beta|^2=2\alpha$ and $\det G=\alpha^3\det H$;
  Sturm counts of the squarefree parts of the characteristic polynomials 
of $\alpha$, $\det H$ and the witness $x(ab)-4$ (respectively,  $x(bc)-4$):  
all conjugates real; 
  $\alpha$ has two positive conjugates; 
  $\det H$ and the witness have four distinct conjugates each, 
  two positive and two negative; zero is not a root;  
  rigorous rational interval enclosures
  (in own implementation: $\pi$ by Machin formula,
 Taylor series with explicit remainder) of the closed form of Lemma \ref{lemdetH}  
for every $\theta_{k,\epsilon}$, all signs decided, in agreement with (5) and with 
the first program ProgramA.p[y;  
  the factorizations $\sigma_8(x(ab))-4=(\sqrt2-1)(\sqrt7-1)$  
and $\sigma_{12}(x(bc))-4=(\sqrt7-\sqrt3)(\tfrac52-\sqrt3)$; 
 using the definitions, the program rebuilds $R_1$, $J$, $H$, $a$, $b$, $c$, $d$ 
from definitions with $\tau=-\frac12(1+\sqrt{-7})$ and checks that: 
$\tau^2+\tau+2=0$, $\tau^3=\frac12(5+\sqrt{-7})$ and $\bar\tau^3=\frac12(5-\sqrt{-7})$; 
that $H$ is hermitian, $R_1^*HR_1=H$, $J^*HJ=H$; that $a$, $b$, $c$, $d$ commute with 
$R_1$, preserve $H$ and have $e_1$ as an eigenvector; that the blocks of $a$, $b$, $c$
 in the basis $(v_a,v_b)$ coincide with the blocks in the data;  
 and the projective orders of the blocks of $a$, $b$, $c$, $d$; 
 for every automorphism $\theta_{k,\epsilon}$ the elements 
$\theta(\det H)$ and $\theta(\alpha)$ of the defining matrices, evaluated by the rational 
interval arithmetic, agree with the closed forms of Lemma \ref{lemdetH},  
 and the closed form with $\epsilon$ replaced by $-\epsilon$ agrees with none of them.

\section{Comparison with the formulas of \cite{Stover}}
\label{appstover}

Section 4 of \cite{Stover} works with $u=e^{2\pi i/15}$ (the case $p=5$) and defines 
$\alpha=2-u^3-\bar u^3$, $\tau=-\frac12(1+\sqrt{-7})$, $\beta=(\bar u^2-u)\tau$, the hermitian 
matrix $H$ with diagonal entries $\alpha$ and the circulant off-diagonal entries 
$\beta$, $\bar\beta$, the generators $R_1$ and $J$, and the elements $R_2=JR_1J^{-1}$, 
$R_3=J^{-1}R_1J$, $a=(R_1R_2)^2$, $b=(R_1R_3)^2$, $c=R_2R_3R_2^{-1}(R_1J)^2$, $d=(abc)^{-1}$. 
Our matrices in Section \ref{secgroups} are the same expressions, with $u=e^{2\pi i/3p}$. 
Theorem 4.6 of \cite{Stover} states, for the groups $\Gamma_1$, $\Gamma_2$ obtained from 
$S(8,\bar\sigma_4)$ and $S(12,\bar\sigma_4)$ with the same definitions apart from the value 
of $u$, that they are non-arithmetic with signatures $(0;2,4,4,8)$ and $(0;2,3,3,4)$ 
and adjoint trace fields $\Q(\sqrt2,\sqrt7)$ and $\Q(\sqrt3,\sqrt7)$, \cite{Deraux}. 
 
The ingredients used in this paper are located in \cite{Stover} as follows: 
 the definition of a modular embedding and Theorem 1.2 (Introduction); 
the stabilizer $W\cong\mathrm U(1,1)$, the group $\Gamma_g$ and the induced group 
$\Gamma$ (Section 2); Galois conjugates $\Gamma^\sigma$ and the criterion for unbounded 
conjugates through the signature of the restricted form (Section 3); 
 the explicit matrices, Remark 4.4 (a fundamental polygon for $p=5$) and Theorem 4.6 
(Section 4). The remark for $p=5$ that two nonidentity embeddings are unbounded and 
one bounded agrees with our computation of Section \ref{secp5}.

\section*{Acknowledgments}

	The author is supported by the Institute of Mathematics, 
        Academy of Sciences of the Czech  
	Republic (RVO 67985840). 
The author would like to thank Ya. Bazaikin, M. Belolipetsky, 
 A. Lytchak and C.T. McMullen for related comments.   

 The material of this paper would be also useful in other areas, 
in particular, in non-formality \cite{BAZ},  
in computations of topological invariants non-commutative geometry of condensed matter theory  
\cite{SK, BVZ, SuZ, ZA, kmmzz}, and cohomology classes in foliation theory \cite{Z1, Z2, Z3}.

	\medskip
	\noindent\textbf{Data Availability.}
	Data sharing is not applicable to this article as no datasets were generated
	or analysed during the current study.
	
	\medskip
	\noindent\textbf{Declarations} 
No AI tools were used when writting this paper. 
	
	\medskip
	\noindent\textbf{Conflict of interest.}
	The author has no conflicts of interest to declare that are relevant to the
	content of this article.


\end{document}